\documentclass[a4paper,reqno,12pt]{amsart}
\usepackage[T1]{fontenc}
\usepackage[utf8]{inputenc}
\usepackage[english]{babel}

\usepackage{graphicx}
\usepackage{amsthm}
\usepackage{amssymb}
\usepackage{mathtools}
\usepackage{amsmath}
\usepackage{amsfonts}
\usepackage{mathrsfs}
\usepackage{esint}
\usepackage{yfonts}
\usepackage{quoting}
\usepackage{graphics}
\usepackage{booktabs}
\usepackage{bm}
\usepackage{bbm}
\usepackage{lmodern}
\usepackage{stmaryrd}
\usepackage{caption}
\usepackage{comment}
\usepackage{enumitem}			
\usepackage{tikz}
\usepackage{bookmark}
\usepackage{pgfplots}
\usepgfplotslibrary{fillbetween}
\usepackage{orcidlink}
\usepackage[mathscr]{euscript}
\usepackage{footmisc} 
\usepackage[normalem]{ulem}
\usepackage{cancel}

\usepackage{hyperref}

\usepackage{cleveref}

\hypersetup{
	colorlinks=true,
	linkcolor=blue,
	citecolor=blue,
	urlcolor=black,
	linktoc=all
}

\usepackage[margin=1.1in]{geometry}

\quotingsetup{font=small}

\theoremstyle{plain}
\newtheorem{proposition}{Proposition}[section]

\theoremstyle{plain}
\newtheorem{theorem}{Theorem}[section]
\numberwithin{equation}{section}	

\theoremstyle{plain}
\newtheorem{lemma}{Lemma}
\numberwithin{lemma}{section}

\theoremstyle{plain}
\newtheorem{corollary}{Corollary}[section]

\theoremstyle{remark}
\newtheorem{remark}{Remark}[section]

\DeclareMathOperator{\ric}{Ric}

\DeclareMathOperator{\Ric}{Ric}
\newcommand{\divg}{\mathrm{div}_g}

\newcommand{\p}{\partial}
\newcommand{\pphi}{\varphi}

\newcommand{\R}{\mathbb{R}}
\newcommand{\Sp}{\mathbb{S}^{n-1}}
\newcommand{\Om}{\Omega}

\newcommand{\lap}[1]{\Delta #1}

\begin{document}
	\title[Semilinear overdetermined problems in Riemannian manifolds]{Rigidity and classification results for semilinear overdetermined problems in Riemannian manifolds}
	
	\author[L. Accornero]{Laura Accornero} 
	\address[L. Accornero]{Dipartimento di Matematica ``Federigo Enriques"\\ Universit\`a degli Studi di Milano\\ Via Cesare Saldini 50, 20133 Milan\\ Italy}
	\email{laura.accornero@unimi.it}
	
	\author[G. Ciraolo]{Giulio Ciraolo}
	\address[G. Ciraolo]{Dipartimento di Matematica ``Federigo Enriques"\\
	Universit\`a degli Studi di Milano\\ Via Cesare Saldini 50, 20133 Milan\\ Italy}
	\email{giulio.ciraolo@unimi.it}

	\author[X. Li]{Xiaoliang Li}
	\address[X. Li]{Dipartimento di Matematica ``Federigo Enriques"\\
	Universit\`a degli Studi di Milano\\ Via Cesare Saldini 50, 20133 Milan\\ Italy}
	\email{xiaoliang.li@unimi.it}


\begin{abstract}
We study Serrin-type overdetermined problems for the critical power equation and the Liouville equation on bounded domains in complete Riemannian manifolds. Under a Ricci lower bound and a differential compatibility condition on a conformal vector field with positive conformal factor, we prove that the existence of a solution admitting constant boundary value forces the domain to be isometric to a geodesic ball in the corresponding simply connected space form. We also classify the solutions explicitly and determine the radius of the ball from the boundary data. The proof combines a curvature-adapted $P$-function with a Pohozaev identity to obtain an Obata-type Hessian equation.
\end{abstract}

\maketitle

\tableofcontents

\section{Introduction}
We study the rigidity imposed by semilinear overdetermined problems on bounded
domains in Riemannian manifolds. Our aim is to determine conditions under which the existence of a solution forces both the domain to be a geodesic ball and its metric to have constant sectional curvature. The equations we consider are the critical Laplace equation and the Liouville equation in dimension $n\geq3$ and $n=2$, respectively: their conformal structure allows us to treat both problems by a common argument and to classify the solutions explicitly.

Let $(M,g)$ be a complete Riemannian manifold of dimension $n\geq2$, and let
$\Omega\subset M$ be a smooth bounded domain with nonempty boundary. For $n\geq3$, we consider positive solutions of
\begin{equation}\label{ourpb}
\begin{cases}
 -\Delta_g u+\frac{n(n-2)}{4}ku=u^{\frac{n+2}{n-2}} & \text{in }\Omega,\\[3pt]
 u=1 & \text{on }\partial\Omega,\\
 \partial_\nu u=-c & \text{on }\partial\Omega,
\end{cases}
\end{equation}
whereas, for $n=2$, we consider
\begin{equation}\label{ourpbliou}
\begin{cases}
 -\Delta_g u+2k=e^u & \text{in }\Omega,\\
 u=0 & \text{on }\partial\Omega,\\
 \partial_\nu u=-c & \text{on }\partial\Omega.
\end{cases}
\end{equation}
Here $k,c\in\R$, $\nu$ is the outward unit normal, and
$\Delta_g=\operatorname{div}_g\nabla_g$.

These problems have a natural interpretation in conformal geometry. When
$n\geq3$ and $R_g=n(n-1)k$, the conformal change $\widetilde g=u^{4/(n-2)}g$ transforms \eqref{ourpb} into the requirements
\begin{equation*}
 R_{\widetilde g}=\frac{4(n-1)}{n-2}\text{ in }\Omega, \quad
 \widetilde g|_{T\partial\Omega}=g|_{T\partial\Omega} \quad\text{and}\quad
 H_{\widetilde g}-H_g=-\frac{2(n-1)}{n-2}c \ \ \text{ on }\partial\Omega,
\end{equation*}
where $R$ and $H$ stand for the scalar curvature and mean curvature\footnote{We used the convention that the mean curvature is the trace of the second fundamental form with respect to the outward normal.}, respectively. In dimension two, when $K_g=k$, problem \eqref{ourpbliou} with the change $\widetilde g=e^u g$ gives instead
\begin{equation*}
 K_{\widetilde g}=\frac12 \text{ in }\Omega, \quad
 \widetilde g|_{T\partial\Omega}=g|_{T\partial\Omega}\quad\text{and}\quad
 h_{\widetilde g}-h_g=-\frac c2 \ \ \text{ on }\partial\Omega,
\end{equation*}
where $K$ and $h$ denote the Gaussian curvature and boundary geodesic curvature, respectively. Thus, for manifolds with constant scalar curvature, the overdetermined data preserve the boundary metric and prescribe a constant change in boundary mean curvature, while neither of the two boundary mean curvatures is assumed to be constant.

The prescribed-curvature equations underlying these conformal changes arise from the boundary Yamabe problem; see, for instance, \cite{Esc90,Esc92a,Esc92b,BVV91,HL99,HL00,Ilias96,Mar05,Mar07,Alm10,BC14,MN17}. The corresponding problems on surfaces
have been studied in connection with uniformization and curvature flows \cite{OPS88,Bre02a,Bre02b}. Here we investigate the additional rigidity
arising when both the boundary value and the normal derivative of the conformal factor are fixed. 

For domains in Euclidean space, Serrin's theorem \cite{Ser71} establishes the rigidity of balls for positive solutions of semilinear equations with zero Dirichlet data and constant normal derivative. Then, Kumaresan and Prajapat \cite{KP98} obtained the corresponding result in hyperbolic space and in a hemisphere of the sphere. In these model geometries, their results, which were derived by the method of moving planes, apply to \eqref{ourpb} after replacing $u$ by $u-1$ when $u>1$, and to \eqref{ourpbliou} when $u>0$. On general Riemannian manifolds, however, the moving plane technique can be unavailable and such overdetermined problems can admit domains that are not geodesic balls; see for instance \cite{FM,DEP}. Even on the sphere, nonspherical Serrin domains exist without a hemisphere restriction \cite{FMW,RSW23}. These constructions concern the torsion problem or other semilinear equations and show why a Riemannian rigidity theorem requires geometric assumptions.

A way to study this question without relying on ambient reflections is to exploit suitable integral inequalities/equalities. This approach is initiated by Weinberger's $P$-function proof \cite{Wein71} of Serrin's theorem for the torsion equation and has been extended to the equation
\begin{equation}\label{eq:affine}
	-\Delta_g w=nkw+1
\end{equation} 
in space forms \cite{CV19}, on model and warped product manifolds \cite{Ron18,FarinaRoncoroni}, and on manifolds admitting a closed conformal vector field \cite{FRS24} or a general conformal vector field \cite{AndradeFreitasMarin}. These arguments combine a Ricci lower bound with a Pohozaev identity and a compatibility condition on the ambient geometry. Related rigidity results have also been obtained in weighted Riemannian manifolds \cite{AccorneroCiraolo} and in sub-Riemannian settings, particularly in groups of Heisenberg type \cite{GarofaloVassilev}. Moreover, in the Euclidean setting, related approaches have also
	been developed for quasilinear elliptic equations of
	$p$-Laplacian type (see e.g. \cite{GarofaloLewis,GarofaloSartori})
	and, more recently, for Serrin problem in rough domains \cite{FigalliZhang2025,FigalliZhang2026}.

For the critical equation and Liouville equation (as in \eqref{ourpb} and \eqref{ourpbliou} with $k=0$ in both) on a complete \emph{noncompact} manifold with nonnegative Ricci curvature, it is introduced in \cite{CFP24} a $P$-function whose constancy yields both classification of the solution and rigidity of the underlying manifold. Connecting this approach with the aforementioned integral method for \eqref{eq:affine}, we adapt the $P$-function in \cite{CFP24} to the curvature parameter $k$ and use the boundary data in \eqref{ourpb}/\eqref{ourpbliou}, together with a Pohozaev identity associated with a conformal vector field, to force its constancy. This gives a unified rigidity and classification result for \eqref{ourpb} and
\eqref{ourpbliou}, for \emph{all} signs of $k$, as we shall see in Theorem \ref{main} below. In particular, the characterization of space-form geometry for the domain is a conclusion of our theorem, \emph{without} assuming the background scalar curvature to be constant.

More precisely, under a Ricci lower bound and a differential compatibility condition on a conformal vector field with positive conformal factor (see \eqref{richp} and \eqref{lapconformal}), we prove that the existence of a solution to \eqref{ourpb}/\eqref{ourpbliou} forces the domain, equipped with its induced metric, to be isometric to a geodesic ball in the corresponding simply connected space form. We also classify the solutions explicitly and determine the radius of the ball.

To be more specific, hereafter we write $\mathbb{S}_k^n$ for the complete simply connected space form of constant sectional curvature $k$, and adopt the convention
\begin{equation}\label{eq:X-phi}
 \mathcal{L}_Xg=\pphi g
\end{equation}
for a conformal vector field $X$ with conformal factor $\pphi$, where $\mathcal{L}$ denotes the Lie derivative. Our main result is as follows.

\begin{theorem}\label{main}
Let $(M,g)$ be a complete Riemannian manifold of dimension $n\geq2$, endowed with a smooth conformal vector field $X$ with conformal factor $\pphi$. Let $\Omega\subset M$ be a smooth bounded domain with nonempty boundary. Assume that, for some $k\in\R$,
\begin{equation}\label{richp}
 \Ric_g\geq(n-1)kg\quad\text{in }\Omega,
\end{equation}
and
\begin{equation}\label{lapconformal}
 \pphi>0,\qquad \lap_g\pphi+nk\pphi\geq0\quad\text{in }\Omega.
\end{equation}
For $n\geq3$, let $u$ be a smooth solution of \eqref{ourpb} satisfying $u>0$ in $\Omega$. For $n=2$, let $u$ be a smooth solution of \eqref{ourpbliou}. In either case, if $k>0$, assume in addition that $u$ is nonconstant.

Then $\Omega$ is a geodesic ball $B_R^g(p)$ isometric to a geodesic ball in $\mathbb{S}_k^n$, and $u$ is radial with respect to $p$.
\end{theorem}

The profile of the solution $u$ and radius of the geodesic ball $B_R^g(p)$ can also be determined explicitly. To state the classification in a common notation, set \footnote{In both cases, the conformally related metric takes the form $\widetilde g=v^{-2}g$.}
\begin{equation}\label{eq:transformations}
 v=\begin{cases}
 u^{-\frac{2}{n-2}}, & n\geq3,\\[2pt]
 e^{-u/2}, & n=2,
 \end{cases}
 \qquad
 \gamma_n=\begin{cases}
 \dfrac{2}{n-2}, & n\geq3,\\
  & \\ 
 \dfrac12, & n=2.
 \end{cases}
\end{equation}

\begin{corollary}\label{intro:classification}
Under the assumptions of Theorem~\ref{main}, we have $c\neq 0$. Define
\begin{equation}\label{C_{n,k}}
 C_{n,k}=\frac n2\gamma_n^2c^2+\gamma_n-\frac n2k,
 \qquad
 \kappa_n=\gamma_n^2c^2+\frac{2\gamma_n}{n}.
\end{equation}
Then
\begin{equation}\label{eq:k}
 k\leq\kappa_n \quad\text{if }c>0,\quad \text{ or }\quad k\geq\kappa_n \quad\text{if }c<0.
\end{equation}
Writing $r=d_g(p,\cdot)$, the transformed solution $v$ as in \eqref{eq:transformations} is
\begin{equation}\label{uex}
 v(r)=\begin{cases}
 1-\dfrac{\gamma_nc}{\sqrt{k}}\cos(\sqrt{k}\,r),
    & k=\kappa_n,\\[9pt]
 1-\dfrac{C_{n,k}}{nk}
       \left(\dfrac{\cos(\sqrt{k}\,r)}{\cos(\sqrt{k}\,R)}-1\right),
    & 0<k\neq \kappa_n,\\[10pt]
 1-\dfrac{C_{n,0}}{2n}(R^2-r^2),
    & k=0,\\[9pt]
 1-\dfrac{C_{n,k}}{nk}
       \left(\dfrac{\cosh(\sqrt{-k}\,r)}{\cosh(\sqrt{-k}\,R)}-1\right),
    & k<0.
 \end{cases}
\end{equation}
The radius $R$ is uniquely determined by
\begin{equation}\label{R}
 \begin{cases}
 R=\dfrac{\pi}{2\sqrt{k}},
    & k=\kappa_n,\\[9pt]
 \tan(\sqrt{k}\,R)=\dfrac{n\gamma_nc\sqrt{k}}{C_{n,k}},
 \  0<R<\dfrac{\pi}{2\sqrt{k}},
    &  0<k\neq \kappa_n,\\[9pt]
 R=\dfrac{n\gamma_nc}{C_{n,0}},
    & k=0,\\[9pt]
 \tanh(\sqrt{-k}\,R)=\dfrac{n\gamma_nc\sqrt{-k}}{C_{n,k}},
    & k<0.
 \end{cases}
\end{equation}
The solution $u$ is recovered from \eqref{eq:transformations}.
\end{corollary}

Note that the geometric assumptions \eqref{richp} and \eqref{lapconformal} are naturally satisfied in suitable domains of the space forms of constant sectional curvature $k$. Indeed, on the Euclidean and hyperbolic space forms, suitable radial conformal fields have factors $1$ and $\cosh(\sqrt{-k}\,r)$, respectively.
On the spherical space form, the corresponding conformal factor is $\cos(\sqrt{k}\,r)$, which is strictly positive on an open hemisphere and vanishes on its boundary. However, assumptions \eqref{richp} and \eqref{lapconformal} (even holding with equality in both) do not by themselves force constant sectional curvature, as we will illustrate in Appendix \ref{appendix} by exhibiting examples on warped products. Hence, the existence of an overdetermined solution supplies the additional rigidity on the geometry of the domain.

\begin{remark} \label{remark1}
The existence of a conformal vector field $X$ whose conformal factor $\phi$ satisfies \eqref{lapconformal}, together with the Ricci curvature bound \eqref{richp}, ensures that the flow generated by $X$ locally expands the metric while the scalar curvature excess $R_g -n(n-1)k$ is nonincreasing along the flow. See Appendix \ref{appendix} for more details.
\end{remark}

\begin{remark}
\label{intro:sign}
Note that the equations in \eqref{ourpb} and \eqref{ourpbliou} admit constant solutions (positive in the case $n\geq 3$) if and only if $k>0$. Moreover, the boundary conditions force any constant solution of \eqref{ourpb} and \eqref{ourpbliou} to be $u\equiv 1$ and $u\equiv 0$, respectively. These solutions occur precisely when $k=\frac{4}{n(n-2)}$ and $k=\frac12$, respectively, with $c=0$ in both cases. Since these constant solutions exist on arbitrary smooth domains, they do not imply any rigidity on $\Om$.
\end{remark}

We briefly describe the structure of the proof. The transformation $v$ as in \eqref{eq:transformations} enables us to introduce a suitable $P$-function (defined precisely in \eqref{Pfunction}) and prove that it satisfies a differential identity involving the Ricci tensor. In particular, under the Ricci assumption \eqref{richp}, the $P$ function can serve as a subsolution to an elliptic equation in $\Om$; see Lemma \ref{lemmadiv}. Then, the maximum principle and overdetermined data in \eqref{ourpb} and \eqref{ourpbliou}, together with a Pohozaev identity associated with $X$, combined with \eqref{lapconformal}, forces $$P=P_0\quad \text{ and }\quad\Delta_g \pphi+nk\pphi =0 \quad\text{ in }\Omega,$$ where $P_0$ is the constant given by \eqref{PpOm}. This implies 
\begin{equation*}
 \nabla_g^2v=\left(\frac{P_0}{n}-kv\right)g
\end{equation*}
and $1-v$ does not change the sign. Hence, applying an Obata-type rigidity theorem for compact manifolds with boundary (see Lemma \ref{obatatypelemma}) yields the isometry with a space-form ball as well as the profiles in Corollary~\ref{intro:classification}.

The paper is organized as follows. Section~2 establishes the Obata-type
result used to obtain metric rigidity. Section~3 introduces the
$P$-function and proves its differential identity. Section~4 derives the
Pohozaev identity, and Section~5 proves Theorem~\ref{main} and
Corollary~\ref{intro:classification}. Appendix~A discusses further
warped product examples illustrating the curvature and conformal-factor
conditions.

\medskip
\noindent\textit{Notation.}
We write $B_R^g(p)$ for the open geodesic ball of radius $R$ centered at $p$, and $\nabla_g$, $\nabla_g^2$, $\divg$ and $\Delta_g$ for the gradient, Hessian, divergence and Laplace--Beltrami operator, respectively. Norms and contractions are taken with respect to $g$ unless otherwise indicated.

\section{An Obata-type result}
This section is devoted to a Tashiro \cite{Tashiro} and Obata \cite{Obata} type result on compact Riemannian manifolds with boundary, which provides the characterization of a geodesic ball in the space form $\mathbb{S}^n_k$ in terms of the existence of a function whose Hessian is conformal on the underlying domain; see Lemma \ref{obatatypelemma} below. This result is a generalization of a related result in \cite{AccorneroCiraolo} and enables us to finally classify the ambient manifold and the positive solution for problem \eqref{ourpb}/\eqref{ourpbliou} in the proof of Theorem \ref{main}.   

We start by recalling that in geodesic polar coordinates, the space form $\mathbb{S}_k^n$ is given by
\begin{equation}\label{eq:spm}
	\mathbb{S}_k^n=\left([0,R_k)\times\Sp, \  dr^2+\mathrm{sn}_k^2(r)\, g_{\Sp}\right),
\end{equation}
where $g_{\Sp}$ denotes the standard round metric on $\Sp$, $r\in [0,R_k)$ is the geodesic distance from a chosen center point,
\begin{equation}\label{eq:snk}
	\mathrm{sn}_k(r):=
	\begin{cases}
		\dfrac{1}{\sqrt{k}}\sin(\sqrt{k}\, r) & \text{if } k>0,\\
		r & \text{if } k=0 \,,\\
		\dfrac{1}{\sqrt{-k}}\sinh(\sqrt{-k}\, r) & \text{if } k<0,
	\end{cases}
\end{equation}
and
\begin{equation*}
	R_k :=
	\begin{cases}
		\dfrac{\pi}{\sqrt{k}} & \text{if } k>0,\\
		+\infty & \text{if } k\leq0,.
	\end{cases}
\end{equation*}
That is, $\mathbb{S}_k^n$ is the round sphere of radius $1/\sqrt{k}$ when $k>0$, the Euclidean space $\mathbb{R}^n$ when $k=0$, and the hyperbolic space of constant sectional curvature $k$ when $k<0$. 

\begin{lemma}\label{obatatypelemma}
	Let $(M,g)$ be a Riemannian manifold of dimension $n\geq 2$ (not necessarily complete) and let $\Om$ be a domain in $M$ with compact closure $\overline\Om^g$ and nonempty boundary $\p\Om$. Assume that there exists $u \in C^0(\overline\Om^g)\cap C^2(\Om)$ such that
	\begin{equation}\label{eqhessu}
		\begin{cases}
			\nabla^2_g u = -\left(\alpha +ku\right)g & \text{in } \Om,\\
			u>0 & \text{in } \Om,\\
			u=0 & \text{on } \p\Om,
		\end{cases}
	\end{equation}
	for constants $k,\alpha \in \R$. 
	
	Then, $u$ has a unique maximum point $p\in\Om$ and $u=u(r)$ is radial, where $r$ is the geodesic distance from $p$ associated with $g$. Meanwhile, $\Om$ is a metric ball $B_R^g(p)$ isometric to a metric ball in the space form $\mathbb{S}_k^n$. Also, if $k\leq 0$, then $\alpha>0$; if $\alpha=0$, then $k>0$. 
	
	Moreover, $u$ is given by
	\begin{equation}\label{ufin}
		u(r)=\begin{cases}
			\frac\alpha k \left(\frac{\cos(\sqrt{k}\, r)}{\cos(\sqrt{k}R)}-1\right)
			& \text{if } k>0, \, \alpha\neq 0,\\
			u(p)\cos(\sqrt{k}\, r) &\text{if }  k>0, \, \alpha=0, \\
			\frac{\alpha(R^2-r^2)}{2}
			& \text{if } k=0,\\
			\frac\alpha k \left(\frac{\cosh(\sqrt{-k}\, r)}{\cosh(\sqrt{-k}R)}-1\right)
			& \text{if } k<0,
		\end{cases} 
	\end{equation}
	where, for $k>0$, the radius $R$ satisfies
	\begin{equation}\label{eq:R}
		\begin{cases}
			0<R<\frac{\pi}{2\sqrt{k}} & \text{if } \alpha>0,\\
			R=\frac{\pi}{2\sqrt{k}} & \text{if } \alpha=0,\\
			\frac{\pi}{2\sqrt{k}}<R \leq \frac{\pi}{\sqrt{k}} & \text{if } \alpha<0.
		\end{cases}
	\end{equation}
\end{lemma}

\begin{proof}
	The proof follows the same argument as in the proof of Lemma 2.3 in \cite{AccorneroCiraolo}, with $\alpha$ in place of $\frac{1}{n}$. The only difference occurs in Step 1 of \cite[Proof of Lemma 2.3]{AccorneroCiraolo}, where it is shown that $p$ is the unique maximum point of $u$ in $\Omega$ by the positivity of $\alpha=\frac{1}{n}$ assumed therein. Therefore, here we shall only verify this step in the present setting for a generic $\alpha$.
	
	As in \cite[Proof of Lemma 2.3]{AccorneroCiraolo}, it can be seen from \cite[Proof of Lemma 6]{FarinaRoncoroni} that $\Omega$ is a metric ball $B_R^g(p)$ centered at a maximum point $p$ of $u$ and that $u$ is radial. Let $q \in \p\Om$. By \cite[Proposition 12]{FarinaRoncoroni}, there exists a minimizing geodesic
	$$
	\gamma_q:[0,R]\to\overline \Om^g
	$$
	joining $p$ to $q$, parametrized by arclength, where
	$$
	\gamma_q(0)=p,\quad \gamma_q(R)=q \quad \text{ and }\quad |\dot\gamma_q|_g=1.
	$$
	Define
	\begin{equation*}
		f(t) := u(\gamma_q(t)) .
	\end{equation*}
	Note that
	\begin{equation}\label{f'g}
		f'(t) = g(\nabla_g u(\gamma_q(t)), \dot{\gamma}_q(t)).
	\end{equation}
	Moreover, $f$ satisfies
	\begin{align*}
		f''(t)&=\frac{d}{dt}g(\nabla_g u(\gamma_q(t)),\dot\gamma_q(t))\\
		&=g\big(\nabla_{\dot\gamma_q}\nabla_g u(\gamma_q(t)),\dot\gamma_q(t)\big)
		+g\big(\nabla_g u(\gamma_q(t)),\nabla_{\dot\gamma_q}\dot\gamma_q(t)\big)\\
		&=\nabla_g^2 u\rvert_{\gamma_q(t)}(\dot\gamma_q(t),\dot\gamma_q(t)) .
	\end{align*}
	Then, from the equation in \eqref{eqhessu} we obtain
	\begin{equation}\label{f_geod}
		f''(t) = -\left(\alpha + k \, f(t) \right).
	\end{equation}
	Since $p$ is a maximum point for $u$, it follows from \eqref{f'g} that
	\begin{equation*}
		f'(0) = 0.
	\end{equation*}
	Recall that $u$ is positive in $\Om$, and thus
	\begin{equation}\label{fpositive}
		f(t) > 0, \quad t \in [0,R).
	\end{equation}
	Solving \eqref{f_geod} with initial conditions $f(0) = u(p)$ and $f'(0) = 0$, we obtain
	\begin{equation}\label{expf}
		f(t) =
		\begin{cases}
			\left( u(p) + \frac{\alpha}{k} \right) \cos(\sqrt{k} \, t) - \frac{\alpha}{k}
			& \text{if } k>0,\\
			u(p)-\frac{\alpha}{2} t^2
			& \text{if } k=0,\\
			\left( u(p) + \frac{\alpha}{k} \right) \cosh(\sqrt{-k} \, t) - \frac{\alpha}{k}
			& \text{if } k<0.
		\end{cases}
	\end{equation}
	Since $u=0$ on $\p\Om$, we have
	\begin{equation}\label{eq:bdc}
		f(R)=u(q)=0.
	\end{equation}
	Note that, since $p$ is a maximum point of $u$, we have $f''(0)\leq0$, and hence by \eqref{f_geod} we get
	$$
	\alpha+ku(p)\geq0.
	$$
	In fact, equality cannot occur, since otherwise, by \eqref{expf}, we would have $f(t)=u(p)>0$ for all $t\in[0,R]$, contradicting \eqref{eq:bdc}.
	Therefore,
	$$
	\alpha+ku(p)>0.
	$$
	In particular, since $u(p)>0$, we deduce that $\alpha>0$ if $k\leq 0$, and that $k>0$ if $\alpha=0$.\\
	Combining \eqref{expf}, \eqref{fpositive} and \eqref{eq:bdc}, we obtain the expression for $f$ given in \eqref{ufin}, with $r$ replaced by $t$, as well
	as the bounds on $R$ in \eqref{eq:R}.\\
	By differentiation,
	\begin{equation*}
		f'(t) =
		\begin{cases}
			-\frac{\alpha}{\sqrt{k}}\,
			\frac{\sin(\sqrt{k}\, t)}{\cos(\sqrt{k}R)}
			& \text{if } k>0, \alpha\neq 0,\\
			-u(p)\sqrt{k}\sin(\sqrt{k}\, t) & \text{if } k>0, \alpha=0,\\
			-\alpha t
			& \text{if } k=0,\\
			-\frac{\alpha}{\sqrt{-k}}\,
			\frac{\sinh(\sqrt{-k}\, t)}{\cosh(\sqrt{-k}R)}
			& \text{if } k<0.
		\end{cases}
	\end{equation*}
	Hence, by \eqref{eq:R} and the fact that $\alpha>0$ if $k\leq 0$, we see that $f'(t)=0$ if and only if $t=0$. Thus, $p$ is the only critical point of $u$ in $\Om$.
\end{proof}

\section{The $P$-function}\label{sec:P}
Throughout the section, let $(M, g)$ be a Riemannian manifold of dimension $n$. We consider positive solutions to
\begin{equation*}
	-\lap_g u +\frac{n(n-2)}{4}ku = u^{\frac{n+2}{n-2}} \quad \text{ in } (M,g), \, n\geq 3,
\end{equation*}
and solutions to
\begin{equation*}
	- \lap_g u +2k = e^{u}\quad \text{ in } (M,g), \, n=2.
\end{equation*}
Note that the transformation $v$ and notion $\gamma_n$ as in \eqref{eq:transformations} bring both equations above into the common form
\begin{equation}\label{intro:transformed-equation}
	\Delta_gv=\frac1v\left(\frac n2|\nabla_gv|_g^2
	+\gamma_n-\frac{nk}{2}v^2\right).
\end{equation}
This motivates us to define 
\begin{equation}\label{Pfunction}
	P= P(v,\nabla_g v):=\frac{1}{v} \left(\frac{n}{2}|\nabla_g v|_g^2+\gamma_n\right) + \frac{n}{2} k v \quad
	\text{ in }(M,g), \, n\geq 2,
\end{equation}
for any smooth positive function $v$ on $(M,g)$. In view of \eqref{intro:transformed-equation},
\begin{equation}\label{eqv}
	P=\lap_g v+nkv \quad \text{ in } (M,g),
\end{equation}
when $v$ satisfies \eqref{intro:transformed-equation}.

By exploiting the Bochner formula, we can establish the following differential identity.

\begin{lemma}\label{lemmadiv}
	Let $P$ be defined by \eqref{Pfunction}. If $v$ is a positive solution to \eqref{eqv}, then it holds
	\begin{equation}\label{divvnablaP}
		\divg (v^{2-n}\nabla_g P) = nv^{1-n}\left(\left|\nabla^2_g v-\frac{\lap_g v}{n}g\right|_g^2 + (\ric_g-(n-1)kg)(\nabla_g v,\nabla_g v) \right)\quad\text{in }(M,g).
	\end{equation}
\end{lemma}

\begin{proof}
	Note that
	$$
	\nabla_g P = -\frac{1}{v} \left(P-\frac{n}{2} kv\right)\nabla_g v + \frac{n}{2}\frac{1}{v} \nabla_g(|\nabla_g v|_g^2) + \frac{nk}{2}\nabla_g v.
	$$
	Since $v$ satisfies \eqref{eqv}, we find
	\begin{equation}\label{nablaP}
		\nabla_g P = -\frac{1}{v} \left(\lap_g v \, \nabla v-\frac{n}{2} \nabla_g (|\nabla_g v|_g^2)\right).
	\end{equation}
	Then, from \eqref{nablaP}, we obtain
	\begin{equation}\label{div1}
		\divg \left(v^{2-n}\nabla_g P\right) =\frac{n}{2}\divg \left(v^{1-n} \nabla_g (|\nabla_g v|_g^2)\right) -\divg \left(v^{1-n}\lap_g v \, \nabla_g v\right).
	\end{equation}
	By using the Bochner formula, one has
	\begin{align}
			& \frac{n}{2}\divg \left(v^{1-n} \nabla_g(|\nabla_g v|_g^2)\right) \notag \\
			= & \, nv^{1-n}\left(g(\nabla_g(\lap_g v),\nabla_g v) + |\nabla^2_g v|_g^2 + \ric_g(\nabla_g v,\nabla_g v)\right) \notag\\
			 & \, + \frac{n(1-n)}{2} v^{-n} g(\nabla_g v,\nabla_g(|\nabla_g v|_g^2)). \label{div2}
	\end{align}
	Moreover, 
	\begin{equation}\label{div3}
		\divg \left(v^{1-n}\lap_g v \, \nabla_g v\right)=(1-n)v^{-n}\lap_g v \, |\nabla_g v|_g^2 + v^{1-n}g(\nabla_g(\lap_g v),\nabla_g v) + v^{1-n}(\lap_g v)^2.
	\end{equation}
	Thus, substituting \eqref{div2} and \eqref{div3} into \eqref{div1}, and then using \eqref{nablaP}, we get
	\begin{align}
		& \divg \left(v^{2-n}\nabla_g P\right) \notag \\
		= &\, v^{1-n}\left(n |\nabla^2_g v|_g^2+n\ric_g(\nabla_g v,\nabla_g v)-(\lap_g v)^2\right)+(n-1)v^{1-n}g(\nabla_g(\lap_g v),\nabla_g v) \notag \\
			& \, + (1-n)v^{-n}\left(\frac{n}{2} g(\nabla_g v,\nabla_g(|\nabla_g v|_g^2))-\lap_g v \, |\nabla_g v|_g^2\right) \notag \\
		= & \, v^{1-n}\left(n |\nabla^2_g v|_g^2+n\ric_g(\nabla_g v,\nabla_g v)-(\lap_g v)^2\right)+(n-1)v^{1-n}g(\nabla_g(\lap_g v),\nabla_g v) \notag\\
			& \, +(1-n)v^{1-n}g(\nabla_g P,\nabla_g v). \label{eq:dvP}
	\end{align}
	Moreover, differentiating \eqref{eqv} yields
	$$
	\nabla_g (\lap_g v) =\nabla_g P-nk\nabla_g v.
	$$
 	Substituting this into \eqref{eq:dvP} concludes \eqref{divvnablaP}, completing the proof.
\end{proof}

\begin{remark}\label{rk:P0}
	Notice that in the case $k=0$, Lemma \ref{lemmadiv} was proved in \cite[Lemma 2.2]{CFP24}.
\end{remark}

\section{Pohozaev-type identity}\label{sec:Poh}
 In this section, we establish certain integral identity for problem \eqref{ourpb}/\eqref{ourpbliou} by exploiting a Pohozaev-type identity for semilinear equations of the form $\lap_g u=f(u)$ in a general Riemannian manifold endowed with a conformal vector field (see Proposition \ref{generalPohozaev} below).
 
 To begin with, recall that a smooth vector field $X$ on a Riemannian manifold $(M,g)$ is said to be a conformal vector field with conformal factor $\pphi\in C^\infty(M)$ if \eqref{eq:X-phi} holds. Taking trace of both sides of \eqref{eq:X-phi} gives
 \begin{equation}\label{divclosedconf}
 	\divg X = \frac{n}{2}\pphi.
 \end{equation}

\begin{proposition}\label{generalPohozaev}
	Let $n\geq 2$. Let $(M,g)$, $X$, $\pphi$ and $\Omega$ be as in Theorem \ref{main}. Let $f\in C^0(\mathbb{R})$ and define
	$$
	F(t):=\int_0^tf(s)\,ds.
	$$
	If $u$ is a smooth solution of
	\begin{equation}\label{eqpoho}
		\lap_g u=f(u) \quad \text{ in } \Om,
	\end{equation}
	then
	\begin{equation}\label{pohozaev}
		\begin{split}
			&\int_\Om F(u)\divg X \, dV_g + \frac{n-2}{2n}\int_\Om |\nabla_g u|_g^2 \divg X \, dV_g\\
			= &\int_{\p\Om} F(u) g(X,\nu)\, d\sigma_g +
			\frac12 \int_{\p\Om}|\nabla_g u|^2 g(X,\nu) \, d\sigma_g
			-
			\int_{\p\Om}g(X,\nabla_g u)g(\nabla_g u,\nu) \, d\sigma_g,
		\end{split}
		\end{equation}
		where $\nu$ is the unit outer normal to $\p\Omega\hookrightarrow(M,g)$. 
\end{proposition}

\begin{proof}
	We shall follow the computations performed as in \cite[Section 7.1.1, Pages 208--209]{MastroliaRigoliSetti}.
	
	Define
	\begin{equation*}
		W := \left(F(u)+\frac12 |\nabla_g u|_g^2\right) X - g(X,\nabla_g u)\nabla_g u.
	\end{equation*}
	Using equation \eqref{eqpoho} together with the formula $\nabla F(u)=f(u)\nabla u$, one has
	\begin{equation}\label{divgW1}
			\divg W = F(u)\divg X +\frac12 g(\nabla_g|\nabla_g u|_g^2, X) + \frac12 |\nabla_g u|_g^2 \divg X - g(\nabla_g g(X,\nabla u),\nabla_g u).
	\end{equation}
	By the identities
	$$
	g(\nabla_g |\nabla_g u|_g^2,X)=2\nabla^2_g u (X,\nabla_g u)
	$$
	and
	$$
	g(\nabla_g (g(X,\nabla_g u)),\nabla_g u)=\nabla^2_g u(\nabla_g u,X)+\frac12 \mathcal{L}_X g(\nabla_g u,\nabla_g u),
	$$
	\eqref{divgW1} is simplified into
	\begin{equation*}
		\divg W =F(u)\divg X+\frac12 |\nabla_g u|_g^2 \, \divg X-\frac12 \mathcal{L}_X g(\nabla_g u,\nabla_g u).
	\end{equation*}
	Moreover, \eqref{eq:X-phi} together with \eqref{divclosedconf}  yields
	\begin{equation}\label{eq:divgw}
		\divg W =F(u)\divg X+\frac{n-2}{2n} |\nabla_g u|_g^2\divg X.
	\end{equation}
	
	Now, integrating \eqref{eq:divgw} over $\Om$ and applying the divergence theorem give \eqref{pohozaev}.
\end{proof}

Proposition \ref{generalPohozaev} applied to problem \eqref{ourpb}/\eqref{ourpbliou} yields the following result.

\begin{lemma}\label{lem:Poh}
	 Let $(M,g)$, $X$, $\pphi$ and $\Omega$ be as in Theorem \ref{main}. Let $u$ be a smooth positive solution of \eqref{ourpb}/\eqref{ourpbliou} and $v$ be as in \eqref{eq:transformations}. Then
	 \begin{equation}\label{eq:pohozaev-unified}
	 		\gamma_nc\int_{\partial\Omega}\varphi\, d\sigma_g
	 		=C_{n,k}\int_\Omega\varphi \, dV_g
	 		-\int_\Omega H_n(v)(\Delta_g\varphi+nk\varphi)\, dV_g,
	 \end{equation}
	 where $\gamma_n$ and $C_{n,k}$ are as in \eqref{eq:transformations} and \eqref{C_{n,k}}, respectively, and
	 \begin{equation}\label{eq:H}
	 	H_n(t):=
	 	\begin{cases}
	 		\frac{t^{2-n}-1}{2-n}, & n\ge3,\\ 
	 		\log t, & n=2.
	 	\end{cases}
	 \end{equation}
\end{lemma}

\begin{proof}
	First, let us consider the case $n\geq 3$, in which, with the notation of \Cref{generalPohozaev}, we have
	$$
	f(u)=-u^{\frac{n+2}{n-2}}+\frac{n(n-2)}{4}ku,
	$$
	and thus
	\begin{equation}\label{Fu}
		F(u)=-\frac{n-2}{2n}u^{\frac{2n}{n-2}}+\frac{n(n-2)}{8}ku^2.
	\end{equation}
	Recalling that $u=1$ and $\nabla_g u=-c\nu$ on $\p\Om$, \eqref{pohozaev} together with  \eqref{Fu} yields
	\begin{align*}
		&\int_\Om \left(-\frac{n-2}{2n}u^{\frac{2n}{n-2}}+\frac{n(n-2)}{8}ku^2\right)\divg X \, dV_g
		+\frac{n-2}{2n}\int_\Om |\nabla_g u|_g^2 \, \divg X \, dV_g\\
		&=
		\frac12 c^2\int_{\p\Om} g(X,\nu) \, d\sigma_g
		+\left(\frac{n(n-2)}{8}k-\frac{n-2}{2n}\right)\int_{\p\Om} g(X,\nu) \, d\sigma_g
		-c^2\int_{\p\Om} g(X,\nu) \, d\sigma_g.
	\end{align*}
	Applying the divergence theorem and using \eqref{divclosedconf}, we conclude
	\begin{equation}\label{poho1}
		\begin{aligned}
			&-\frac{n-2}{2n}\int_\Om u^{\frac{2n}{n-2}}\pphi \, dV_g
			+\frac{n(n-2)}{8}k\int_\Om u^2\pphi \, dV_g
			+\frac{n-2}{2n}\int_\Om |\nabla_g u|_g^2 \, \pphi \, dV_g\\
			&=\left(-\frac{c^2}{2}+\frac{n(n-2)}{8}k-\frac{n-2}{2n}\right)\int_\Om \pphi \, dV_g.
		\end{aligned}
	\end{equation}
	Note that by integration by parts,
		\begin{align*}
			\int_\Om |\nabla_g u|_g^2\, \pphi \, dV_g
			&=-\int_\Om u\,\divg(\pphi\nabla_g u)\, dV_g
			+\int_{\p\Om}u\pphi \, g(\nabla_g u,\nu)\, d\sigma_g \\
			&=-\int_\Om u \pphi \lap_g u \, dV_g
			-\int_\Om ug(\nabla_g u,\nabla_g\pphi)\, dV_g
			+\int_{\p\Om}u\pphi \, g(\nabla_g u,\nu)\, d\sigma_g.
		\end{align*}
	Hence, by the equation and boundary condition in \eqref{ourpb}, we deduce
	\begin{align}
			& \int_\Om |\nabla_g u|_g^2\,\pphi \, dV_g \notag\\
			= & \int_\Om \pphi u^{\frac{2n}{n-2}} \, dV_g
			-\frac{n(n-2)}{4}k\int_\Om \pphi u^2 \, dV_g -\int_\Om u g(\nabla_g u,\nabla_g\pphi)\, dV_g
			-c\int_{\p\Om}\pphi \, d\sigma_g. \label{intderu}
	\end{align}
	Substituting \eqref{intderu} into \eqref{poho1} gives 
	\begin{equation*}
		c\int_{\p\Om}\pphi\, d\sigma_g
		=
		\frac n2k\int_\Om u^2\pphi\, dV_g
		-\int_\Om ug(\nabla_g u,\nabla_g\pphi)\, dV_g
		+\left(
		1-\frac{n^2}{4}k+\frac{nc^2}{n-2}
		\right)
		\int_\Om\pphi\, dV_g.
	\end{equation*}
	Now, in terms of $u^2=v^{2-n}$, $u\nabla_g u=-\gamma_n^{-1}v^{1-n}\nabla_g v$ and 
	$$
	\nabla_g H_n(v)=v^{1-n}\nabla_g v,\qquad
	\frac{n\gamma_nk}{2}v^{2-n}=-nkH_n(v)+	\frac{n\gamma_nk}{2},
	$$
	we deduce that
	\begin{equation*}
		\gamma_nc\int_{\partial\Omega}\varphi\, d\sigma_g
			=\int_\Omega g(\nabla_g H_n(v), \nabla_g\varphi)\, dV_g
			-nk\int_\Omega H_n(v)\varphi \, dV_g
			+C_{n,k}\int_\Omega\varphi\, dV_g.
		\end{equation*}
	Finally, since $H_n(v)=0$ on $\partial\Omega$, integration by parts gives
	$$
	\int_\Omega g(\nabla_g H_n(v), \nabla_g\varphi) \, dV_g
	=-\int_\Omega H_n(v)\Delta_g\varphi \, dV_g,
	$$
	and hence \eqref{eq:pohozaev-unified}.
	
	Likewise, the case $n=2$ can be easily verified the same way, so we omit the details. We just mention that, by using
	$$
	F(u)=2ku-e^u+1, \qquad v=e^{-u/2},
	$$
	we obtain	
	\begin{equation*}
	\frac c2\int_{\partial\Omega}\varphi\,d\sigma_g={}-\frac12\int_\Omega
	\langle\nabla u,\nabla\varphi\rangle\,dV_g +k\int_\Omega u\varphi\,dV_g+\left(\frac{c^2}{4}+\frac12-k\right)
	\int_\Omega\varphi\,dV_g.
	\end{equation*}
	Since
	$$
	H_2(v)=\log v=-\frac u2,
	$$
	we immediately obtain \eqref{eq:pohozaev-unified} with
	$$
	C_{2,k}=\frac{c^2}{4}+\frac12-k.
	$$
	The proof is completed.
\end{proof}

\section{Proof of \Cref{main}}\label{sec:pf}

As commented in the introduction, the proof consist in using Pohozaev-type identity in Lemma \ref{lem:Poh} to show the constancy of the $P$-function associated with the solution and then applying Obata-type result in Lemma \ref{obatatypelemma}. \Cref{intro:classification} is obtained simultaneously. This is a unified approach for problems \eqref{ourpb} and \eqref{ourpbliou}, as well as for any $k \in \mathbb{R}$. 

\begin{proof}[Proof of \Cref{main}]
	Let $v$ and $P$ be defined as in \eqref{eq:transformations} and \eqref{Pfunction}, respectively. From the boundary conditions in \eqref{ourpb}/\eqref{ourpbliou}, note that $P$ is a constant on $\partial \Omega$:
	\begin{equation}\label{PpOm}
		P=P_0:=C_{n,k}+nk
		\quad \text{ on } \p\Om,
	\end{equation}
	where $C_{n,k}$ is as in \eqref{C_{n,k}}.
	 By \Cref{lemmadiv} and \eqref{richp}, we obtain
	\begin{equation*}
		\divg (v^{2-n}\nabla P)\geq 0.
	\end{equation*}
	Thus, the maximum principle and \eqref{PpOm} imply
	\begin{equation}\label{firstcase}
		P\leq P_0\quad \text{ in } \Om.
	\end{equation}
	Since $v$ satisfies \eqref{eqv}, by the divergence theorem we have
	\begin{align*}
		\int_\Om P \pphi \, dV_g  &= \int_\Om (\lap_g v+nkv)\pphi \, dV_g\\
		&=\gamma_nc\int_{\partial\Omega}\varphi\, d\sigma_g
		+nk\int_\Omega\varphi \, dV_g
		+\int_\Omega(v-1)(\Delta_g\varphi+nk\varphi)\, dV_g.
	\end{align*}
	Substituting \eqref{eq:pohozaev-unified} into above, we infer that
	\begin{equation}\label{eq:master-identity}
			\int_\Omega(P-P_0)\varphi\, dV_g
			=\int_\Omega (v-1-H_n(v))(\Delta_g\varphi+nk\varphi)\, dV_g,
	\end{equation}
	with $H_n$ given by \eqref{eq:H}. Observe that for any $t>0$, 
	$$
	t-1-H_n(t)\geq 0
	$$ 
	and the equality holds only at $t=1$. This, together with \eqref{lapconformal} and \eqref{firstcase}, forces that the both sides of \eqref{eq:master-identity} vanish, thus leading to 
	\begin{equation}\label{eq:double-rigidity}
		P= P_0\quad\text{ and }\quad (v-1-H_n(v))(\Delta_g\varphi+nk\varphi)=0
		\quad\text{ in }\Omega.
	\end{equation}
	
 Consequently, by \eqref{eqv}, \Cref{lemmadiv} and \eqref{richp}, we obtain
	\begin{equation}\label{hessv}
		\nabla^2_g v=\frac{\lap_g v}{n}\, g = \frac{P_0-nkv}{n} g.
	\end{equation}
If $v=1$ on a nonempty open subset of $\Om$, then $P_0=nk$. Hence, along geodesics with initial point in this subset, \eqref{hessv} reduces to a second-order ODE of the form as in \eqref{f_geod}, with initial conditions given by $v=1$ and $\nabla_g v=0$. Then the uniqueness for the resulting ODE, applied successively along piecewise geodesic paths in $\Omega$, gives $v \equiv 1$. Therefore, since $v$ is nonconstant, the set $\{v\neq 1\}$ is dense in $\Omega$. Since $v-1-H_n(v)>0$ on this set, \eqref{eq:double-rigidity} yields $\lap_g\pphi+nk\pphi=0$ on $\{v\neq 1\}$. By continuity, we thus obtain
\begin{equation}\label{eq:phi-equality}
	\Delta_g\varphi+nk\varphi=0
	\quad\text{ in }\Omega.
\end{equation}

	Let $\lambda_1=\lambda_1(\Omega)$ be the first Dirichlet eigenvalue of $-\Delta_g$ in $\Omega$, with $\phi_1>0$ one of associated eigenfunctions. It is known that $\lambda_1$ is simple. Multiplying \eqref{eq:phi-equality} by $\phi_1$ and integrating by parts yield
	\begin{equation*}
		\left(nk-\lambda_1\right)\int_{\Om}\pphi\phi_1=\int_{\partial\Om} \frac{\partial \phi_1}{\partial \nu}\pphi\leq 0.
	\end{equation*}
	Hence, $\lambda_1 \geq n k$. We next show $\tilde{v}:=1-v$ does not change the sign.

	Indeed, note that
	\begin{equation}\label{eq:tildev}
		-\Delta_g \tilde{v} -nk \tilde{v}=C_{n,k}.
	\end{equation}
	If $C_{n,k}>0$ (i.e. $k<\kappa_n$) and $\lambda_1>nk$, then testing \eqref{eq:tildev} with $w=\max \{-\tilde{v}, 0\}$ gives 
	\begin{equation}\label{eq:w}
		0 \leq C_{n,k} \int_{\Omega} w =-\int_{\Omega}\left|\nabla_g w\right|^2 +n k \int_{\Omega}w^2 \leq-\left(\lambda_1-n k\right) \int_{\Omega}w^2.
	\end{equation}
It follows that $w=0$ and thus $\tilde{v}\geq 0$ in $\Om$. Hence, the strong maximum principle gives $\tilde{v}>0$ in $\Om$ and $c>0$. Likewise, if $C_{n,k}<0$ (i.e. $k>\kappa_n$) and $\lambda_1>nk$, the same argument applied to $-\tilde{v}$ gives $\tilde{v}<0$ in $\Om$ and $c<0$. If $C_{n,k}=0$ (i.e. $k=\kappa_n$), then \eqref{eq:tildev} implies that $nk$ is a Dirichlet eigenvalue with $\tilde v$ its eigenfunction, so $\lambda_1=nk$. Actually, when $\lambda_1=nk$, it is seen from \eqref{eq:w} that $C_{n,k}$ must vanish, so that $\tilde v$ is a first eigenfunction and does not change the sign.

By \eqref{hessv} and \eqref{PpOm}, we now deduce that $|\tilde v|$ fulfills
	\begin{equation*}
		\begin{cases}
				\nabla^2 |\tilde v| =-\left(\frac{|C_{n,k}|}{n}+k|\tilde v|\right)g & \text{in }\Omega,\\
				|\tilde v|>0 & \text{in }\Omega,\\
				\tilde v=0 & \text{on }\p\Om.
		\end{cases}
	\end{equation*}
Applying \Cref{obatatypelemma} with
	\begin{equation}\label{alpha}
		\alpha=\frac{|C_{n,k}|}{n}
	\end{equation}
	to $|\tilde v|$, we hence obtain that $\tilde v$ is radial and $(\Om, g)$ is a geodesic ball $B_R^g(p)$ isometric to a geodesic ball in the space form $\mathbb{S}_k^n$. Moreover, we see that $|\tilde v|$ is explicitly given by \eqref{ufin} with $\alpha$ given in \eqref{alpha}, showing \eqref{uex}. As for the relation \eqref{R} fulfilled by the radius $R$, it is an immediate consequence of exploiting the explicit representation of $v$ and the Neumann boundary condition in \eqref{ourpb}/\eqref{ourpbliou} with $\Omega=B_R^g(p)$.

	It remains to verify that the function $u$ given by \eqref{eq:transformations} and \eqref{uex} truly solves problem \eqref{ourpb}/\eqref{ourpbliou}, which can be done after a straightforward computation and thus is omitted. This completes the proof.
\end{proof}

\appendix

\section{} \label{appendix}

In this appendix, we discuss the geometrical assumptions \eqref{richp} and \eqref{lapconformal} made in \Cref{main}. We first give more details of Remark \ref{remark1} about the interpretation of \eqref{lapconformal}. Then we show that \eqref{richp} and \eqref{lapconformal} do not automatically imply that $\Om$ is isometric to a domain in the space form $\mathbb{S}_k^n$. Indeed, for any $n\geq 2$ and $k\in\mathbb{R}$, we shall present examples of warped products $M$ with \eqref{richp} and \eqref{lapconformal} holding entirely on $M$, but for which one can find a geodesic ball with nonconstant sectional curvature $k$.

\subsection{Geometric interpretation of \eqref{lapconformal}}

Let $F$ be the local flow generated by $X$, and set $F_t(\cdot)=F(t,\cdot)$. Then, $F_t$ is a diffeomorphism onto its image and $F_0=\operatorname{Id}_M$. By \eqref{eq:X-phi}, we have
$$
\frac{d}{dt}\left(F_t^*g\right)_p=\left(F_t^*\mathcal{L}_Xg\right)_p=\pphi(F_t(p))(F_t^*g)_p
$$
for every $p\in M$ and every $t$ for which the flow is defined at $p$.
Integrating with respect to $t$, we obtain
$$
(F_t^*g)_p=\exp\left(\int_0^t\pphi(F_s(p))\,ds\right)g_p \qquad \forall p \in M.
$$
Thus, $F_t^*g$ and $g$ are conformally equivalent. Moreover, the positivity of $\pphi$ in \eqref{lapconformal} means that the conformal flow locally expands the metric.
	
Regarding the differential inequality in \eqref{lapconformal}, it connects to the evolution of the scalar curvature $R_g$ along $X$. From \eqref{eq:X-phi}, one has (see, e.g., \cite[Lemma 2.2]{AndradeFreitasMarin})
$$
X(R_g)=-(n-1)\lap_g\pphi-R_g\pphi.
$$
Let $q=R_g-n(n-1)k$. Then
$$
X(q)+\pphi q=-(n-1)(\lap_g\pphi+nk\pphi).
$$
Hence, the differential inequality in \eqref{lapconformal} is equivalent to
\begin{equation}\label{Xq}
	X(q)\leq-\pphi q.
\end{equation}
Note that, by \eqref{richp}, we have $q\geq0$ in $\Omega$.
For any $p\in\Omega$, let $F^{(p)}(t)=F(t,p)$ be the integral curve of $X$ issuing from $p$, namely,
$$
\frac{d}{dt}F^{(p)}(t)=X_{F^{(p)}(t)},\qquad F^{(p)}(0)=p.
$$
Along such a curve, \eqref{Xq} reads
$$
\frac{d}{dt}\left(q(F^{(p)}(t))\right)\leq-\pphi(F^{(p)}(t))q(F^{(p)}(t)).
$$
Integrating this differential inequality, we obtain
$$
0\leq q(F^{(p)}(t))\leq q(p)\exp\left(-\int_0^t\pphi(F^{(p)}(s))\,ds\right),
$$
for every $t\geq0$ such that $F^{(p)}([0,t])\subset\Omega$.
In particular, the scalar curvature excess $q$ is nonincreasing along the conformal flow.

\subsection{Examples}
We first recall some known facts related to warped products. Let 
\begin{equation}\label{eq:warped}
	(M,g)=\left(I \times N, \, d r^2+\sigma^2 g_N\right),
\end{equation}
where $I\subset\R$ is an interval, $(N,g_N)$ is a complete Riemannian manifold of dimension $n-1$, and $\sigma=\sigma(r)$ is a smooth positive function on $I$. Then there hold (see e.g. \cite{Besse})
\begin{equation}\label{ricwarped}
	\ric_g=\ric_{g_N}
	-\left(\sigma(r)\sigma''(r)+(n-2)(\sigma'(r))^2\right)g_N
	-(n-1)\frac{\sigma''(r)}{\sigma(r)}dr\otimes dr
\end{equation}
and 
\begin{equation}\label{lapwarped}
	\lap_g u=\frac{\p^2u}{\p r^2} + (n-1)\frac{\sigma'}{\sigma}\frac{\p u}{\p r} + \frac{1}{\sigma^2}\lap_{g_N}u.
\end{equation}
Also, if $U$ and $V$ are tangent to $(N,g_N)$ and linearly independent, then the sectional curvature $K_g$ on $(M,g)$ satisfies (see e.g. \cite{BishopONeill})
\begin{equation}\label{sectwarped} 
	K_g(\frac{\p}{\p r},U) = -\frac{\sigma''}{\sigma}, \qquad K_g(U,V) = \frac{K_{g_N}(U,V)-(\sigma')^2}{\sigma^2}.
\end{equation}

Moreover, since for a vector field of the form $Y=f(r)\frac{\p}{\p r}$, 
\begin{equation*}
	\mathcal{L}_{Y}g
	= 2f'(r)dr\otimes dr
	+ 2f(r)\frac{\sigma'(r)}{\sigma(r)}\sigma^2(r)g_N,
\end{equation*}
one has that the vector field defined by
\begin{equation}\label{eq:X}
	X=\frac{\sigma}{2}\frac{\p}{\p r}
\end{equation}
is conformal on $(M,g)$ with the conformal factor $\sigma'$. 
Thus, if $\pphi=\sigma'$ satisfies \eqref{lapconformal} with equality, then by \eqref{lapwarped} we derive that 
\begin{equation*}
	\sigma\sigma'''+(n-1)\sigma'\sigma''+nk\sigma\sigma'=0,
\end{equation*}
which implies
\begin{equation}\label{eq:sigma-lapconform}
	2\sigma\sigma'' + (n-2)(\sigma')^2 + nk \sigma^2=C
\end{equation}
for some constant $C\in\mathbb{R}$. 

In particular, if $\sigma(r)$ takes $\mathrm{sn}_k(r)$ as defined in \eqref{eq:snk} (such as when $(M,g)$ is the space form $\mathbb{S}_k^n$ given by \eqref{eq:spm}), then $X$ defined in \eqref{eq:X} is a conformal vector field with conformal factor
\begin{equation}\label{pphi}
	\pphi=\,\mathrm{sn}_k'(r)=
	\begin{cases}
		\cos(\sqrt{k}\,r) & \text{if } k>0,\\
		1 & \text{if } k=0,\\
		\cosh(\sqrt{-k}\,r) & \text{if } k<0;
	\end{cases}
\end{equation}
in this case, it can be verified that 
  \begin{equation}\label{eq:phi-snk}
  	 \pphi''+k\pphi=0\qquad\text{and}\qquad (\pphi')^2+k\pphi^2=k,
  \end{equation}
from which \eqref{lapwarped} yields
\begin{equation}\label{lapconfspacef}
	-\lap_g \pphi =nk \pphi.
\end{equation}

\subsubsection{The case $n\geq3$}

Let $(M,g)$ be as in \eqref{eq:warped} where 
\begin{equation*}
	I=
	\begin{cases}
		I=(0,+\infty) & \text{if }k\leq0,\\
		I=(0,\frac{\pi}{2\sqrt{k}}) & \text{if }k>0,\\
	\end{cases}
\end{equation*}
$\sigma(r)=\mathrm{sn}_k(r)$ as given in \eqref{eq:snk}, and $(N,g_N)$ satisfies
\begin{equation}\label{eq:ricgn}
	\ric_{g_N}\geq(n-2)g_N \qquad\text{but}\qquad K_{g_N}\not\equiv 1.
\end{equation}
By \eqref{eq:phi-snk} and \eqref{ricwarped}, we can infer that
\begin{align*}
	\ric_g & = \ric_{g_N}-\left(-k \sigma^2+(n-2)(1-k \sigma^2)\right)g_N
	+(n-1)k \, dr\otimes dr\\
	& = (n-1)kg + (\ric_{g_N}-(n-2)g_N).
\end{align*}
Hence, in view of \eqref{eq:ricgn}, \eqref{richp} is satisfied. Also, from \eqref{lapconfspacef}, $X$ defined in \eqref{eq:X} is a conformal vector field with conformal factor $\pphi$ satisfying the equality case of assumption \eqref{lapconformal}.

Note from \eqref{eq:ricgn} that there exist $p\in N$ and linearly independent $U,V\in T_pN$ such that
$$
K_{g_N}(U,V)\neq 1.
$$
By \eqref{sectwarped} and \eqref{eq:phi-snk}, we have at $q=(r_0,p)\in (M,g)$ with arbitrary $r_0\in I$,
$$
K_g(\frac{\p}{\p r},U)= k,
$$
whereas
\begin{equation}\label{eq:Kg0}
	K_g(U,V)= k+ \frac{K_{g_N}(U,V)-1}{\mathrm{sn}_k^2(r_0)} \neq k.
\end{equation}
Thus, there exists a sufficiently small geodesic ball $B_\varepsilon^g(q)\subset (M,g)$ that fulfills \eqref{richp} and \eqref{lapconformal} but cannot be isometric to a domain in the space form $\mathbb{S}_{k}^n$, as otherwise, the sectional curvature $K_g$ should be identical to $k$, contradicting \eqref{eq:Kg0}.  

\subsubsection{The case $n=2$}
Let $(M,g)$ be as in \eqref{eq:warped}. Note that in this case 
\begin{equation*}
	\ric_g=K_g \, g.
\end{equation*} 
As discussed before, if \eqref{lapconformal} holds with equality for the conformal factor $\pphi=\sigma'$ associated with the conformal vector field $X$ given by \eqref{eq:X}, then \eqref{eq:sigma-lapconform} holds, i.e. 
\begin{equation}\label{eq:ode-sigma}
	\sigma''=\frac{C}{2\sigma}-k\sigma.
\end{equation}
Thus, if $C<0$, then by \eqref{sectwarped},
\begin{equation*}
	K_g= -\frac{\sigma''}{\sigma}=k-\frac{C}{2\sigma^2} >k.
\end{equation*}
By standard ODE theory, there exists a local solution $\sigma$ to \eqref{eq:ode-sigma}, with $C<0$ and the initial conditions
$$
\sigma(0)=a>0\qquad\text{and}\qquad \sigma'(0)=b>0 .
$$
Then for such $\sigma$ and $q=(0,p)$ with arbitrary $p\in N$, one can find a sufficiently small geodesic ball $B_\varepsilon^g(q)\subset (M,g)$ that fulfills \eqref{richp} and \eqref{lapconformal} but cannot be isometric to a domain in the space form $\mathbb{S}_{k}^n$.

\section*{AI Statement} During the preparation of this manuscript, the authors used AI solely to improve readability and check grammar. After using this tool, the authors reviewed and edited the content as needed and take full responsibility for the content of the publication.

\section*{Acknowledgements}
The authors are members of the Gruppo Nazionale per l'Analisi Matematica, la Probabilit\`a e le loro Applicazioni (GNAMPA) of the Istituto Nazionale di Alta Matematica (INdAM, Italy). G. Ciraolo and X. Li have been partially supported by the INdAM - GNAMPA Project 2026, CUP \#E53C25002010001\#. 

X. Li thanks Dr. Yabo Yang for her interest in the topic of this manuscript and for pleasant exchanges.

\end{document}